\UseRawInputEncoding 
\documentclass[11pt,a4paper]{article}
\usepackage{amsfonts}
\usepackage{amssymb}
\usepackage{mathrsfs}
\usepackage{amsmath}
\usepackage{booktabs}
\usepackage{epsf,epsfig,amsfonts,amsgen,indentfirst}
\usepackage{amsmath,amstext,amsbsy,amsopn,amsthm,bbding,wasysym}
\usepackage{multicol,mathdots}
\usepackage{subfigure}
\usepackage[numbers,sort&compress]{natbib}
\allowdisplaybreaks

\newtheorem{theorem}{Theorem}[section]

\newtheorem{lemma}[theorem]{Lemma}

\newtheorem{problem}[theorem]{Problem}

\begin{document}
\setlength{\emergencystretch}{5em}
\title
{\LARGE \textbf{Two open problems on monomial immanants and normalized immanants
\thanks{Supported by NSFC (No. 12261071) and NSF of Qinghai Province (No. 2025-ZJ-902T).} }}

\author{Xiangshuai Dong$^a$, Tingzeng Wu$^{b,c}$\thanks{{Corresponding author.\newline
\emph{E-mail addresses}: mathtzwu@163.com, a3566293588@163.com
}} \\
{\small $^{a}$ School of Mathematical Sciences, Xiamen University,  }\\
{\small  Xiamen, 361005,  P.R.~China} \\
{\small $^{b}$ School of Mathematics and Statistics, Qinghai Minzu University, }\\
{\small  Xining, Qinghai 810007, P.R.~China} \\
{\small $^{c}$ Qinghai Institute of Applied Mathematics, Xining, Qinghai 810007, P.R.~China}}
\date{}

\maketitle
\noindent {\bf Abstract:} Lieb's permanental dominance conjecture is a classical and long-standing problem that remains open.
For hook partitions, Heyfron not only verified this conjecture but also determined the dominance order among the corresponding normalized immanants.
Using the nonnegativity of sums of monomial immanants indexed by partitions of a fixed length, Skandera extended Heyfron's result to totally nonnegative matrices.
Building on these results, Skandera posed two open problems.
The first problem is how to express the sum of monomial immanants indexed by partitions of a fixed length so that its nonnegativity on totally nonnegative matrices is immediately apparent.
The second problem is how to characterize the dominance relation between two arbitrary normalized immanants, separately for totally nonnegative matrices and for Hermitian positive semidefinite matrices.
In this paper, we give solutions to these two problems.


\section{Introduction}\label{sec1}
Let $\chi_\lambda$ be an irreducible character of the symmetric group $S_n$. For an $n \times n$ matrix $A=(a_{ij})$, the generalized matrix function {\em immanant} of $A$ associated with $\chi_\lambda$ is defined by
\begin{eqnarray*}
\operatorname{Imm}_{\chi_{\lambda}}(A) = \sum_{\sigma \in S_{n}} \chi_{\lambda}(\sigma) \prod_{i=1}^n a_{i,\sigma(i)}.
\end{eqnarray*}
The {\em determinant} and the {\em permanent} are the immanants corresponding to the sign character and the trivial character, respectively, that is,
$\operatorname{det} A=\operatorname{Imm}_{\chi_{(1^n)}}(A)$ and $\operatorname{per} A=\operatorname{Imm}_{\chi_{(n)}}(A)$. Generalized matrix function immanants have been extensively studied \cite{don1,don2,li1,yu}.
Let $e$ be the identity permutation of $S_n$, and let $d_\lambda=\chi_{\lambda}(e)$ be the degree of the character $\chi_{\lambda}$. The {\em normalized immanant} associated with $\lambda$ is defined by
\[
 D_\lambda(A)=\frac{\operatorname{Imm}_{\chi_{\lambda}}(A)}{d_\lambda}.
\]

Denote by $\operatorname{TNN}_n$ and $\operatorname{HPSD}_n$ the sets of $n \times n$ totally nonnegative matrices and Hermitian positive semidefinite matrices, respectively.
A real matrix is called totally nonnegative if all of its minors are nonnegative, and strictly totally positive if all of its minors are positive.
Here $A\in\operatorname{HPSD}_n$ means that $A=A^*$ and $z^*Az\ge0$ for every $z\in\mathbb C^n$, where $A^*$ denotes the conjugate transpose. Let $n$ be a positive integer. A sequence of positive integers $\lambda=(\lambda_1,\ldots,\lambda_\ell)$ is called a {\em partition} of $n$, written $\lambda\vdash n$, if
$\lambda_1\ge\cdots\ge\lambda_\ell>0$ and $\sum_{i=1}^{\ell}\lambda_i=n$.
The integer $\lambda_i$ is called the $i$-th part of $\lambda$, and $\ell$ is called the length of $\lambda$, denoted by $\ell(\lambda)$.
Let $\lambda$ and $\mu$ be two partitions of $n$, and let $\mathcal A$ be either the class $\operatorname{TNN}_n$ of $n \times n$ totally nonnegative matrices or the class $\operatorname{HPSD}_n$ of $n \times n$ Hermitian positive semidefinite matrices. If $D_\lambda(A)\ge D_\mu(A)$
holds for every $A\in\mathcal A$, we write $\lambda\succeq_{\mathcal A}\mu$.
Let $\lambda_k=(k,1^{n-k})$, $1\le k\le n$.
The immanant $\operatorname{Imm}_{\chi_{\lambda_k}}$ associated with $\lambda_k$ is called a {\em hook immanant}.
Heyfron \cite{hey} proved that every $A\in\operatorname{HPSD}_n$ satisfies
\[
 \operatorname{det} A=D_{\lambda_1}(A)\le D_{\lambda_2}(A)\le\cdots
 \le D_{\lambda_n}(A)=\operatorname{per} A.
\]
Skandera \cite{ska} proved that for every $A\in\operatorname{TNN}_n$ and every $1\le k<n$, one also has $D_{\lambda_k}(A)\le D_{\lambda_{k+1}}(A)$.

For a class function $f$ on $S_n$, replacing $\chi_{\lambda}$ in the definition of immanants by $f$ gives a matrix function denoted by $\operatorname{Imm}_f$. Let $\nu\vdash n$ mean that $\nu$ is a partition of $n$, and let $\ell(\nu)$ be the length of $\nu$, i.e., the number of its nonzero parts.
Under the Frobenius characteristic map, let $\phi^\nu$ be the class function corresponding to the monomial symmetric function $m_\nu$, and call $\operatorname{Imm}_{\phi^\nu}$ the {\em monomial immanant} associated with the partition $\nu$.
For $1\le r\le n$, set
\[
 F_{n,r}(A)=\sum_{\substack{\nu\vdash n\\ \ell(\nu)=r}}\operatorname{Imm}_{\phi^\nu}(A),
\]
and call it the sum of monomial immanants of length $r$, or simply the {\em length sum}.
Let $[n]=\{1,\ldots,n\}$. For equinumerous index sets $I,J\subseteq[n]$, let $A[I,J]$ be the submatrix obtained by taking the rows in $I$ and the columns in $J$,
with both row and column indices arranged in increasing order. Denote by $\Delta_{I,J}=\operatorname{det} A[I,J]$ the corresponding minor, and abbreviate the principal minor $\Delta_{I,I}$ as $\Delta_I$.
Let $I^c=[n]\setminus I$, and set $\Delta_\varnothing=1$. Let $S\subseteq[n]$, $k\in[n]\setminus S$, and let
$L=(i_1,\ldots,i_q)$ be an ordered list consisting of distinct indices from $[n]\setminus(S\cup\{k\})$,
where $q\ge0$. When $\Delta_S\ne0$, set
\[
 \mathcal C_S(k;L)=
 \frac{\prod_{b=0}^{q}\Delta_{S\cup\{v_b\},\,S\cup\{v_{b+1}\}}}
      {\Delta_S^{q+1}},
 \qquad (v_0,\ldots,v_{q+1})=(k,i_1,\ldots,i_q,k).
\]
For $U\subseteq[n]$, denote by $\mathcal L(U;r)$ the set of all ordered tuples of lists $(L_1,\ldots,L_r)$, where each list may be empty and the concatenation of these lists in order gives a permutation of $U$.
Let $m$ be a positive integer, let $d\ge2$ be even, and let $F\in\mathbb Q[x_1,\ldots,x_m]$ be a homogeneous polynomial of degree $d$. We allow $F=0$, in which case the specified $d$ is still used. Set
\[
 R_F=\mathbb Q[x_1,\ldots,x_m]\big/
 \big\langle (d+2)x_i^{d+1}+\partial_iF:1\le i\le m\big\rangle,
 \qquad \mathcal B=\{0,\ldots,d\}^m,
\]
where $\partial_iF=\partial F/\partial x_i$. For $\alpha=(\alpha_1,\ldots,\alpha_m)\in\mathbb Z_{\ge0}^m$, let $x^\alpha=x_1^{\alpha_1}\cdots x_m^{\alpha_m}$, and denote its residue class in $R_F$ still by $x^\alpha$. For $a\in R_F$, let $M_a$ be the multiplication map $u\mapsto au$ on $R_F$. The bilinear form $(u,v)\mapsto\operatorname{tr}(M_{uv})$ is called the {\em trace form} of $R_F$, where $\operatorname{tr}$ denotes the trace of a linear map. Under the basis $\{x^\alpha:\alpha\in\mathcal B\}$ consisting of monomial residue classes, denote the matrix of the trace form of $R_F$ by
\[
 H(F)=\big[\operatorname{tr}(M_{x^{\alpha+\gamma}})\big]_{\alpha,\gamma\in\mathcal B}.
\]
Let $n\ge3$, $m=(n-1)^2$, $\lambda,\mu\vdash n$, and set
\[
 P(A)=d_\lambda d_\mu\bigl(D_\lambda(A)-D_\mu(A)\bigr).
\]
For $\operatorname{HPSD}_n$, take an $n \times n$ lower triangular matrix $V=(v_{ij})$ whose last column is zero, and set
\[
 v_{11}=\cdots=v_{n-1,n-1}=v_{n,n-1}=s,
\]
where $s$ is a real variable. The remaining entries $v_{j+1,j}$ $(1\le j\le n-2)$ on the first subdiagonal are taken as independent real variables. When $i>j+1$, the real and imaginary parts of $v_{ij}$ are taken as independent real variables. Let $F_H=P(VV^*)$, whose homogeneous degree is taken to be $2n$.
For $\operatorname{TNN}_n$, set
\[
 X_j^-(t)=I+tE_{j+1,j},\qquad
 X_j^+(t)=I+tE_{j,j+1},\qquad 1\le j<n,
\]
where $E_{ab}$ is the matrix unit. Concatenate $(j,j-1,\ldots,1)$ in the order $j=1,\ldots,n-1$, and denote the resulting index sequence by $\mathbf i=(i_1,\ldots,i_N)$, where $N=n(n-1)/2$.
Set
\[
 L=X_{i_1}^-(u_1)\cdots X_{i_N}^-(u_N),\qquad
 U=X_{i_N}^+(v_N)\cdots X_{i_1}^+(v_1),
\]
where the parameters of the factors are independent. Let $E_0=\operatorname{diag}(1,\ldots,1,0)$. In $LE_0U$, for each $1\le j<n$, fix the parameter of the first factor in $L$ with index $j$ to be $1$,
and fix the parameter of the first factor in $U$ with index $n-1$ to be $1$. Replace each of the remaining factors $I+tE_{ab}$ by $s^2I+y_c^2E_{ab}$, where $s$ is a common real variable and $y_1,\ldots,y_{m-1}$ are independent real variables. Denote the resulting matrix by $W$, and let $F_T=P(W)$, whose homogeneous degree is taken to be $2n(m-1)$. For $n \times n$ Hermitian positive semidefinite matrices and $n \times n$ totally nonnegative matrices, define respectively
\[
 H_{\operatorname{HPSD}_n}(\lambda,\mu)=H(F_H),\qquad
 H_{\operatorname{TNN}_n}(\lambda,\mu)=H(F_T).
\]
Let $\operatorname{sig} H$ be the difference between the number of positive eigenvalues and the number of negative eigenvalues of a real symmetric matrix $H$, where eigenvalues are counted with multiplicity.

Skandera \cite{ska} used planar networks to prove that $F_{n,r}(A)\ge0$ for every $A\in\operatorname{TNN}_n$, and raised the following two problems.

\begin{problem}\label{prob1}
\textup{(Skandera, \cite{ska}).} For each $1\le r\le n$, give an expression for $F_{n,r}$ from which its nonnegativity on totally nonnegative matrices is directly visible.
\end{problem}

\begin{problem}\label{prob2}
\textup{(Skandera, \cite{ska}).} For $\mathcal A=\operatorname{TNN}_n$ and $\mathcal A=\operatorname{HPSD}_n$, characterize the ordered pairs of partitions $(\lambda,\mu)$ satisfying $\lambda\succeq_{\mathcal A}\mu$.
\end{problem}

We first consider Problem~\ref{prob1}. For a singular totally nonnegative matrix, the principal minor $\Delta_S$ used in constructing the minor quotient $\mathcal C_S(k;L)$ may vanish. To handle this, we use a sequence of positive principal minors to give the following expansion, i.e.,

\begin{theorem}\label{thm1}
Let $1\le r\le n$. For an $r$-element set $K=\{k_1<\cdots<k_r\}\subseteq[n]$, set $S_0=\varnothing$ and $S_a=\{k_1,\ldots,k_a\}$ $(1\le a\le r)$.

\noindent\textup{(i)} If $A\in\operatorname{TNN}_n$, then
\begin{equation}\label{eq1}
 F_{n,r}(A)=
 \sum_{\substack{K\subseteq[n],\ |K|=r\\ \Delta_K>0}}
 \ \sum_{(L_1,\ldots,L_r)\in\mathcal L(K^c;r)}
             \prod_{a=1}^r\mathcal C_{S_{a-1}}(k_a;L_a).
\end{equation}
Every term on the right-hand side of \eqref{eq1} is nonnegative, and all denominators are positive. If there is no $r$-element set $K$ with $\Delta_K>0$, the right-hand side is taken to be zero.

\noindent\textup{(ii)} If every minor of an $n \times n$ real matrix $A$ of order at most $r$ is nonnegative, then $F_{n,r}(A)\ge0$. For each $2\le r\le n$, there exists an $n \times n$ real matrix $A$ of rank $r$ such that all its minors of order at most $r-1$ are nonnegative, while $F_{n,r}(A)<0$.
\end{theorem}

Regarding Problem~\ref{prob2}, Stembridge \cite{ste} showed that when $\mathcal A=\operatorname{TNN}_n$ or $\mathcal A=\operatorname{HPSD}_n$, a necessary condition for $\lambda\succeq_{\mathcal A}\mu$ is
\[
  \frac{K_{\lambda\nu}}{d_\lambda}\ge
  \frac{K_{\mu\nu}}{d_\mu}\qquad (\nu\vdash n),
\]
where $K_{\lambda\nu}$ is a Kostka number. For totally nonnegative matrices, McNulty \cite{mcn} proved that this condition is also sufficient when $n\le10$.  For Hermitian positive semidefinite matrices, Pate \cite{pate} studied the case in which two normalized immanants are incomparable. Barrett et al. \cite{bhl} characterized class function inequalities on $4 \times 4$ positive semidefinite matrices. In this paper we prove that when $n\ge2$, comparing two normalized immanants on $n \times n$ totally nonnegative matrices or on $n \times n$ Hermitian positive semidefinite matrices only requires examining matrices of rank $n-1$ in the corresponding class. On this basis, we give a finite algebraic criterion for deciding whether $\lambda\succeq_{\mathcal A}\mu$ holds when $n\ge3$. That is,

\begin{theorem}\label{thm2}
Let $n\ge2$, $\lambda,\mu\vdash n$, and $\mathcal A\in\{\operatorname{TNN}_n,\operatorname{HPSD}_n\}$.

\noindent\textup{(i)} $\lambda\succeq_{\mathcal A}\mu$ if and only if $D_\lambda(A)\ge D_\mu(A)$ holds for every matrix $A\in\mathcal A$ of rank $n-1$. For $\operatorname{TNN}_n$, it suffices to check matrices of rank $n-1$ all of whose minors of orders $1$ through $n-1$ are positive. Whether $\mathcal A=\operatorname{TNN}_n$ or $\mathcal A=\operatorname{HPSD}_n$, checking only matrices in $\mathcal A$ of rank at most $n-2$ is insufficient to determine the comparison relation for all pairs of partitions.

\noindent\textup{(ii)} Let $n\ge3$ and $m=(n-1)^2$. The rational symmetric matrix $H_{\mathcal A}(\lambda,\mu)$ satisfies
\[
 \lambda\succeq_{\mathcal A}\mu
 \quad\Longleftrightarrow\quad \operatorname{sig} H_{\mathcal A}(\lambda,\mu)=1.
\]
When $\mathcal A=\operatorname{HPSD}_n$, $H_{\mathcal A}(\lambda,\mu)=H(F_H)$, whose order is $(2n+1)^m$. When $\mathcal A=\operatorname{TNN}_n$, $H_{\mathcal A}(\lambda,\mu)=H(F_T)$, whose order is $\bigl(2n(m-1)+1\bigr)^m$.
\end{theorem}

Section 2 gives some definitions and lemmas. In Section 3, we obtain a minor-quotient expansion for the length sum of monomial immanants and prove the optimality of the minor orders. In Section 4, we determine the optimal rank bound required for comparing normalized immanants and use trace forms to give a finite criterion. Section 5 gives a brief summary.

\section{Preliminaries}\label{sec2}

In this section, we give some definitions and lemmas, which will be used in the proofs of Theorem~\ref{thm1} and Theorem~\ref{thm2}.

For a partition $\lambda=(\lambda_1,\ldots,\lambda_\ell)$, align the rows of boxes to the left and place $\lambda_i$ boxes in row $i$; the resulting diagram is called the Young diagram of $\lambda$. Fill the diagram with positive integers so that the rows weakly increase from left to right and the columns strictly increase from top to bottom; the resulting table is called a semistandard Young tableau of shape $\lambda$. If the integer $i$ appears exactly $\nu_i$ times, then $\nu=(\nu_1,\nu_2,\ldots)$ is called the content of the tableau. The number of semistandard Young tableaux of shape $\lambda$ and content $\nu$ is called the Kostka number, denoted by $K_{\lambda\nu}$.
Write a permutation $w\in S_n$ as a product of disjoint cycles, counting fixed points as cycles of length $1$. Arrange the cycle lengths in weakly decreasing order; the resulting partition $\rho$ is called the cycle type of $w$. Permutations with the same cycle type form a conjugacy class, and $f(\rho)$ denotes the value of a class function $f$ on this conjugacy class. Let $m_j(\rho)$ be the number of parts of $\rho$ equal to $j$, and let $p_j=\sum_{i\ge1} x_i^j$ be the $j$-th power-sum symmetric function. The Frobenius characteristic map sends a class function $f$ to the symmetric function
\[
 \operatorname{ch}(f)=\sum_{\rho\vdash n}\frac{f(\rho)}{z_\rho}p_\rho,\qquad
 z_\rho=\prod_{j\ge1}j^{m_j(\rho)}m_j(\rho)!,\quad p_\rho=\prod_i p_{\rho_i}.
\]
Under this map, the irreducible character $\chi_{\lambda}$ corresponds to the Schur function $s_\lambda$. The monomial symmetric function $m_\nu$ is the sum of the distinct monomials whose nonzero exponents, arranged in weakly decreasing order, equal $\nu$.
Let $J_b$ be the $b \times b$ all-ones matrix, and set $J_\nu=J_{\nu_1}\oplus\cdots\oplus J_{\nu_{\ell(\nu)}}$.
For a matrix $X$, the matrix $XX^*$ is called the Gram matrix of the row vectors of $X$.
If $\Delta_{I,J}\ge0$ for all index sets $I,J$ with $1\le |I|=|J|\le q$, then we say that all minors of orders $1$ through $q$ of the real matrix $A$ are nonnegative. We adopt the convention that the determinant and permanent of the empty matrix are both $1$, and that binomial coefficients with indices out of range are $0$.
When $\Delta_S\ne0$, let $B^S=(b^S_{uv})$ be the Schur complement of $A$ with respect to $A[S,S]$, that is,
\[
 B^S=A[S^c,S^c]-A[S^c,S]A[S,S]^{-1}A[S,S^c],\qquad B^\varnothing=A.
\]
For $u\in S^c$, let $\epsilon_S(u)=(-1)^{|\{i\in S:i>u\}|}$.
For two disjoint subsets $S,U$ of $[n]$, set
\[
 R_U(S)=\sum_{T\subseteq U}(-1)^{|T|}\Delta_{S\cup T}
                         \,\operatorname{per} A[U\setminus T,U\setminus T].
\]
Let $\mathcal O(U)$ be the set of all ordered lists consisting of distinct elements of $U$, including the empty list. For $L\in\mathcal O(U)$, let $\underline L$ be the set of elements of $L$, and let $|L|$ be its length.

\begin{lemma}[Sagan, \cite{sagan}]\label{lem1}
\textup{(i)} Let $\lambda,\mu\vdash n$. The character expansion corresponding to the Schur function expansion $s_\lambda=\sum_{\nu\vdash n}K_{\lambda\nu}m_\nu$ is
$\chi_{\lambda}=\sum_{\nu\vdash n}K_{\lambda\nu}\phi^\nu$. For any $n \times n$ matrix $A$,
\[
 D_\lambda(A)-D_\mu(A)=\sum_{\nu\vdash n}
 \left(\frac{K_{\lambda\nu}}{d_\lambda}-
       \frac{K_{\mu\nu}}{d_\mu}\right)\operatorname{Imm}_{\phi^\nu}(A).
\]

\noindent\textup{(ii)} For the hook partition $(n-j,1^j)$, one has $d_{(n-j,1^j)}=\binom{n-1}{j}$ $(0\le j<n)$.
\end{lemma}

\begin{lemma}[Stembridge, \cite{ste}]\label{lem2}
Let $\lambda,\nu\vdash n$. Then $J_\nu\in\operatorname{TNN}_n\cap\operatorname{HPSD}_n$, and
\[
 D_\lambda(J_\nu)=\frac{\prod_{i=1}^{\ell(\nu)}\nu_i!}{d_\lambda}\,K_{\lambda\nu}.
\]
\end{lemma}

\begin{lemma}[McNulty, \cite{mcn}]\label{lem3}
Let $\lambda,\mu\vdash n$. When $n\le10$, $\lambda\succeq_{\operatorname{TNN}_n}\mu$ if and only if $K_{\lambda\nu}/d_\lambda\ge K_{\mu\nu}/d_\mu$ for every $\nu\vdash n$.
\end{lemma}

\begin{lemma}[Tang, \cite{tang}]\label{lem4}
For every $A\in\operatorname{TNN}_n$ and every $\nu\vdash n$, one has $\operatorname{Imm}_{\phi^\nu}(A)\ge0$.
\end{lemma}

\begin{lemma}[Skandera, \cite{ska}]\label{lem5}
Let $A$ be an $n \times n$ complex matrix, and set $T_j(A)=\operatorname{Imm}_{\chi_{(n-j,1^j)}}(A)$, $0\le j<n$. For $0\le j<n$,
\[
 T_j(A)=\sum_{r=j+1}^{n}\binom{r-1}{j}F_{n,r}(A).
\]
\end{lemma}

\begin{lemma}[Sra, \cite{sra}]\label{lem6}
Let $A$ be an $n \times n$ complex matrix, and set $T_j(A)=\operatorname{Imm}_{\chi_{(n-j,1^j)}}(A)$, $0\le j<n$. For any $u\in\mathbb C$,
\[
 \sum_{I\subseteq[n]}(-u)^{|I|}\Delta_I\,\operatorname{per} A[I^c,I^c]
    =(1-u)\sum_{j=0}^{n-1}(-u)^j T_j(A).
\]
\end{lemma}

\begin{lemma}\label{lem7}
Let $A$ be an $n \times n$ complex matrix. Then
\[
 \sum_{r=1}^{n} F_{n,r}(A)t^r
   =\sum_{I\subseteq[n]}(t-1)^{|I|}\Delta_I\,\operatorname{per} A[I^c,I^c].
\]
\end{lemma}
\begin{proof}
By Lemma~\ref{lem6}, after the substitution $u=1-t$, the right-hand side of the identity becomes $t\sum_{j=0}^{n-1}(t-1)^j T_j(A)$. Replace each $T_j(A)$ by the expansion given in Lemma~\ref{lem5}. For fixed $r$, only the terms with $0\le j\le r-1$ contain $F_{n,r}(A)$. By the binomial theorem, the sum of the coefficients of $F_{n,r}(A)$ in these terms is
$t\sum_{j=0}^{r-1}\binom{r-1}{j}(t-1)^j=t^r$. Summing over $r=1,\ldots,n$ gives the generating identity for $F_{n,r}(A)$ in $r$.
\end{proof}

\begin{lemma}[Brualdi and Schneider, \cite{bru}]\label{lem8}
Let $A$ be an $n \times n$ matrix, $S\subseteq[n]$, and $\Delta_S\ne0$.

\noindent\textup{(i)} For $T\subseteq S^c$,
\[
 \operatorname{det} B^S[T,T]=\frac{\Delta_{S\cup T}}{\Delta_S}.
\]

\noindent\textup{(ii)} For $u,v\in S^c$,
\[
 b^S_{uv}=\epsilon_S(u)\epsilon_S(v)
       \frac{\Delta_{S\cup\{u\},S\cup\{v\}}}{\Delta_S}.
\]
\end{lemma}

\begin{lemma}[Fallat and Johnson, \cite{fj}]\label{lem9}
\textup{(i)} Let $C=(1/(x_i+y_j))_{1\le i\le m,\,1\le j\le n}$,
where $0<x_1<\cdots<x_m$ and $0<y_1<\cdots<y_n$.
For any $I=\{i_1<\cdots<i_q\}\subseteq[m]$,
$J=\{j_1<\cdots<j_q\}\subseteq[n]$, $q\ge1$,
\[
 \operatorname{det} C[I,J]=
 \frac{\displaystyle\prod_{1\le a<b\le q}
       (x_{i_b}-x_{i_a})(y_{j_b}-y_{j_a})}
      {\displaystyle\prod_{a,b=1}^q(x_{i_a}+y_{j_b})}>0.
\]

\noindent\textup{(ii)} Let $X,Y$ be $m\times h$ and $h\times n$ matrices, respectively.
For any $I\subseteq[m]$, $J\subseteq[n]$ with $|I|=|J|=q$,
\[
 \operatorname{det} (XY)[I,J]=\sum_{\substack{K\subseteq[h]\\ |K|=q}}
                  \operatorname{det} X[I,K]\operatorname{det} Y[K,J].
\]
In particular, the product of two totally nonnegative matrices is still totally nonnegative.

\noindent\textup{(iii)} Let $A\in\operatorname{TNN}_n$. For any two disjoint subsets $S,T$ of $[n]$,
one has $0\le\Delta_{S\cup T}\le\Delta_S\Delta_T$.
\end{lemma}

\begin{lemma}[Whitney, \cite{whitney}]\label{lem10}
For every $A\in\operatorname{TNN}_n$, there exists a sequence of $n \times n$ strictly totally positive matrices $A_l$
such that $A_l$ converges entrywise to $A$ as $l\to\infty$.
\end{lemma}

\begin{lemma}[Belton et al., \cite{bgkp}]\label{lem11}
Let $A$ be a real matrix, $1\le q\le\operatorname{rank} A$. If all minors of $A$ of order at most $q$ are nonnegative, then there exists a matrix sequence $A_l\to A$ such that each $A_l$ has the same rank as $A$ and all minors of $A_l$ of order at most $q$ are positive. If $A$ is totally nonnegative, then one can moreover make each $A_l$ totally nonnegative.
\end{lemma}

\begin{lemma}\label{lem12}
Let $S,U\subseteq[n]$ with $S\cap U=\varnothing$. Then $R_\varnothing(S)=\Delta_S$, and if $U\ne\varnothing$, then $R_U(\varnothing)=0$. If $k\in[n]\setminus(S\cup U)$ and $\Delta_S\ne0$, then
\[
 R_U(S\cup\{k\})=\sum_{L\in\mathcal O(U)}
       \mathcal C_S(k;L) R_{U\setminus\underline L}(S).
\]
\end{lemma}
\begin{proof}
When $U=\varnothing$, the sum defining $R_U(S)$ contains only the term $T=\varnothing$, so $R_\varnothing(S)=\Delta_S$. When $U\ne\varnothing$, Lemma~\ref{lem7} gives the generating identity for the length sum of $A[U,U]$. Since every term on the left-hand side contains a positive power of $t$, the left-hand side is zero at $t=0$. The value of the right-hand side at $t=0$ is
\[
 \sum_{T\subseteq U}(-1)^{|T|}\Delta_T\,\operatorname{per} A[U\setminus T,U\setminus T]
 =R_U(\varnothing),
\]
hence $R_U(\varnothing)=0$.

Let $B=B^S$ and fix $T\subseteq U$. In the permutation expansion of $\operatorname{det} B[T\cup\{k\},T\cup\{k\}]$, write the cycle containing $k$ as $(k,i_1,\ldots,i_q)$, and set $L=(i_1,\ldots,i_q)$. When $k$ is a fixed point, $L$ is the empty list. The sign of this cycle is $(-1)^q$. Each index $u$ in the cycle occurs once as a row index and once as a column index in the product of the corresponding matrix entries; therefore, by Lemma~\ref{lem8} (ii), the product of the signs introduced is $\prod_{u\in\{k\}\cup\underline L}\epsilon_S(u)^2=1$. The product of these matrix entries is exactly $\mathcal C_S(k;L)$. After fixing $L$, the signed sum over the permutations of the remaining indices gives $\operatorname{det} B[T\setminus\underline L,T\setminus\underline L]$. Multiplying both sides of the expansion by $\Delta_S$ and using Lemma~\ref{lem8} (i) yields
\[
 \Delta_{S\cup\{k\}\cup T}
   =\sum_{L\in\mathcal O(T)}(-1)^{|L|}\mathcal C_S(k;L)
                        \Delta_{S\cup(T\setminus\underline L)}.
\]
Substitute the expansion of the principal minor $\Delta_{S\cup\{k\}\cup T}$ into the definition of $R_U(S\cup\{k\})$ and first sum over $L\in\mathcal O(U)$. After fixing $L$, a set $T\subseteq U$ containing $\underline L$ can be written uniquely as $T=\underline L\cup V$, where $V\subseteq U\setminus\underline L$. Then $(-1)^{|T|+|L|}=(-1)^{|V|}$, and $U\setminus T=(U\setminus\underline L)\setminus V$. Hence the coefficient of $\mathcal C_S(k;L)$ is exactly $R_{U\setminus\underline L}(S)$, which gives $R_U(S\cup\{k\})=\sum_{L\in\mathcal O(U)}\mathcal C_S(k;L) R_{U\setminus\underline L}(S)$.
\end{proof}

\begin{lemma}[Grone et al., \cite{gmw}]\label{lem13}
Let $k\ge2$, and let $C=\bigl(\begin{smallmatrix}C_0&u\\ u^*&c\end{smallmatrix}\bigr)$
be a $k \times k$ Hermitian positive definite matrix, where $C_0$ is the leading $(k-1)\times(k-1)$ principal submatrix of $C$. Let
\[
 b=c-u^*C_0^{-1}u=\frac{\operatorname{det} C}{\operatorname{det} C_0}.
\]
Then $b>0$, and $C-bE_{kk}$ is a Hermitian positive semidefinite matrix of rank $k-1$.
\end{lemma}

\begin{lemma}[Fomin and Zelevinsky, \cite{fz}]\label{lem14}
Let $k\ge2$, $N=k(k-1)/2$. Concatenate $(1),(2,1),\ldots,(k-1,k-2,\ldots,1)$ in order,
and denote the resulting sequence by $(i_1,\ldots,i_N)$.
Every $k \times k$ strictly totally positive matrix $C$ can be written as
\[
 C=L\operatorname{diag}(b_1,\ldots,b_k)U,\qquad
 L=X^-_{i_1}(u_1)\cdots X^-_{i_N}(u_N),\quad
 U=X^+_{i_N}(v_N)\cdots X^+_{i_1}(v_1),
\]
where $b_j,u_a,v_a$ are all positive numbers.
\end{lemma}

\begin{lemma}[Cox et al., \cite{clo}]\label{lem15}
Fix a monomial order in $\mathbb Q[x_1,\ldots,x_m]$. Suppose that the leading monomials of the nonzero polynomials $g_1,\ldots,g_s$ are pairwise coprime, and let $I=\langle g_1,\ldots,g_s\rangle$. Then $g_1,\ldots,g_s$ form a Gr\"obner basis of $I$. The residue classes of the monomials that are not divisible by any leading monomial of $g_1,\ldots,g_s$ form a basis of the quotient algebra $\mathbb Q[x_1,\ldots,x_m]/I$.
\end{lemma}

\begin{lemma}[Basu et al., \cite{basu}]\label{lem16}
Let $I=\langle g_1,\ldots,g_s\rangle\subseteq\mathbb Q[x_1,\ldots,x_m]$,
and suppose that the quotient algebra $R=\mathbb Q[x_1,\ldots,x_m]/I$ is finite-dimensional over $\mathbb Q$.
Take a basis $u_1,\ldots,u_N$ of $R$, and let $M_a$ be the multiplication map
$v\mapsto av$ on $R$. Then the signature of the rational symmetric matrix
\[
 H=\bigl[\operatorname{tr}(M_{u_i u_j})\bigr]_{1\le i,j\le N}
\]
equals the number of distinct solutions of $g_1=\cdots=g_s=0$ in $\mathbb R^m$.
\end{lemma}

\begin{lemma}[Stembridge, \cite{ste}]\label{lem17}
Let $n\ge2$, let $A=(a_{ij})$ be an $n \times n$ complex matrix, and let $\beta=(2,1^{n-2})$. Then
\[
 F_{n,n-1}(A)=\operatorname{Imm}_{\phi^\beta}(A)
 =\sum_{i=1}^n a_{ii}\Delta_{[n]\setminus\{i\}}-n\operatorname{det} A.
\]
\end{lemma}

\begin{lemma}[Hanzon and Jibetean, \cite{hj}]\label{lem18}
Let $m$ and $k$ be positive integers, and let $p\in\mathbb R[x_1,\ldots,x_m]$ be a polynomial of total degree less than $2k$, where $p=0$ is allowed. Then for every $\varepsilon>0$, the polynomial
\[
 q_\varepsilon(x)=p(x)+\varepsilon\sum_{i=1}^m x_i^{2k}
\]
attains its minimum on $\mathbb R^m$.
\end{lemma}

\begin{lemma}\label{lem19}
Let $m$ be a positive integer, let $d\ge2$ be even, and let $F\in\mathbb Q[x_1,\ldots,x_m]$ be a homogeneous polynomial of degree $d$, where $F=0$ is allowed. Then $H(F)$ is a rational symmetric matrix of order $(d+1)^m$, and $F(x)\ge 0$ for all $x\in\mathbb R^m$ if and only if $\operatorname{sig}H(F)=1$.
\end{lemma}

\begin{proof}
We first prove that $F$ takes a negative value on $\mathbb R^m$ if and only if the polynomial
\[
 G(x)=F(x)+\sum_{i=1}^m x_i^{d+2}
\]
has a nonzero real critical point.

Since $d+2$ is even and greater than $d$, Lemma~\ref{lem18} implies that $G$ attains its minimum on $\mathbb R^m$.
If there exists $v\in\mathbb R^m$ such that $F(v)<0$, then by the homogeneity of $F$,
\[
 G(tv)=t^d\left(F(v)+t^2\sum_{i=1}^m v_i^{d+2}\right).
\]
For sufficiently small $t>0$, the expression in parentheses is negative, hence $G(tv)<0$. Since $G(0)=0$, the minimum of $G$ is attained at some nonzero point $x$. Then $\partial_iG(x)=0$ for every $1\le i\le m$, that is, $x$ is a nonzero real critical point of $G$. Conversely, let $x$ be a nonzero real critical point of $G$. Then $\partial_iF(x)=-(d+2)x_i^{d+1}$ for every $i$. Differentiating $F(tx)=t^dF(x)$ with respect to $t$ and setting $t=1$ gives
\[
 dF(x)=\sum_i x_i\partial_iF(x)=-(d+2)\sum_i x_i^{d+2}<0.
\]
Since $d\ge2$, each $\partial_iG$ vanishes at the origin, so the origin is a real critical point of $G$. Therefore, $F$ takes a negative value if and only if $G$ has another nonzero real critical point. Hence $F$ is nonnegative on $\mathbb R^m$ if and only if the origin is the only real solution of $\partial_1G=\cdots=\partial_mG=0$.
Under the graded lexicographic order, the leading monomial of $\partial_iG=(d+2)x_i^{d+1}+\partial_iF$ is $x_i^{d+1}$. These leading monomials are pairwise coprime. By Lemma~\ref{lem15}, the polynomials $\partial_iG$ form a Gr\"obner basis, which shows that a basis of $R_F$ consists exactly of the residue classes of monomials all of whose exponents are at most $d$. This basis has $(d+1)^m$ elements.
Arrange the basis elements $x^\alpha$ according to the lexicographic order of the indices $\alpha\in\mathcal B$. Fix $\alpha,\gamma\in\mathcal B$. To compute the $(\alpha,\gamma)$ entry of $H(F)$, for each $\beta\in\mathcal B$, first multiply the basis element $x^\beta$ by $x^{\alpha+\gamma}$, obtaining $x^{\alpha+\gamma+\beta}$. If a term contains a factor $x_i^{d+1}$, replace this factor by using the relation $x_i^{d+1}=-\partial_iF/(d+2)$ in the quotient algebra and expand. Since $\partial_iF$ is either zero or homogeneous of degree $d-1$, each nonzero monomial produced by one substitution has total degree lower than that of the original term by $2$. Repeating the substitution until all exponents are at most $d$ gives the basis expansion of $x^{\alpha+\gamma+\beta}$ in $R_F$:
\[
 x^{\alpha+\gamma+\beta}=\sum_{\delta\in\mathcal B}c_{\delta\beta}x^\delta.
\]
The basis expansion is unique, and the substitutions involve only rational coefficients, so $c_{\delta\beta}\in\mathbb Q$. Arranged in the order of $\delta$, these coefficients form the column of the matrix of the multiplication map $M_{x^{\alpha+\gamma}}$ indexed by $\beta$. The sum of the diagonal entries $\sum_{\beta\in\mathcal B}c_{\beta\beta}$ is exactly $H(F)_{\alpha,\gamma}$. Interchanging $\alpha$ and $\gamma$ gives the same multiplication map, which shows that $H(F)$ is a rational symmetric matrix. Applying Lemma~\ref{lem16} to the ideal $\langle\partial_1G,\ldots,\partial_mG\rangle$, we obtain that $\operatorname{sig}H(F)$ equals the number of distinct solutions in $\mathbb R^m$ of the system
\[
 (d+2)x_i^{d+1}+\partial_iF(x)=0,\qquad 1\le i\le m.
\]
These solutions are exactly the real critical points of $G$, including the origin. Therefore, $\operatorname{sig}H(F)=1$ if and only if the origin is the only real critical point of $G$, which holds if and only if $F$ is nonnegative on $\mathbb R^m$.
\end{proof}

\section{Proof of Theorem~\ref{thm1}}\label{sec3}

By Lemma~\ref{lem7}, the coefficient of $t^r$ on the left-hand side of the generating identity for the length sums is $F_{n,r}(A)$. The factor $(t-1)^{|I|}$ on the right-hand side contains no $t^r$ term when $|I|<r$. When $|I|\ge r$, by the binomial theorem the coefficient of its $t^r$ term is $(-1)^{|I|-r}\binom{|I|}{r}$, where $\binom{|I|}{r}$ is the number of $r$-element subsets $K$ of $I$. After fixing $K$, every $I$ containing $K$ can be written uniquely as $I=K\cup T$, where $T\subseteq K^c$. Then $|I|-r=|T|$ and $I^c=K^c\setminus T$. By the definition of $R_{K^c}(K)$, we obtain
\[
\begin{aligned}
 F_{n,r}(A)
 &=\sum_{|I|\ge r}(-1)^{|I|-r}\binom{|I|}{r}\Delta_I\,\operatorname{per} A[I^c,I^c]\\
 &=\sum_{|K|=r}R_{K^c}(K).
\end{aligned}
\]

(i) Assume that $A$ is totally nonnegative. If $\Delta_K=0$, then for every $T\subseteq K^c$, Lemma~\ref{lem9}(iii) gives $0\le\Delta_{K\cup T}\le\Delta_K\Delta_T=0$. By the definition of $R_{K^c}(K)$, we have $R_{K^c}(K)=0$. If $\Delta_K>0$, let $K=\{k_1,\ldots,k_r\}$ with $k_1<\cdots<k_r$. Set $S_0=\varnothing$ and $S_a=\{k_1,\ldots,k_a\}$ $(1\le a\le r)$. By Lemma~\ref{lem9}(iii), $0<\Delta_K\le\Delta_{S_a}\Delta_{K\setminus S_a}$, and since both $\Delta_{S_a}$ and $\Delta_{K\setminus S_a}$ are nonnegative, we have $\Delta_{S_a}>0$. Starting from $U_r=K^c$, expand $R_{U_a}(S_a)$ for $a=r,r-1,\ldots,1$. Since $S_a=S_{a-1}\cup\{k_a\}$, $U_a\subseteq K^c$, and $\Delta_{S_{a-1}}>0$, the sets $S_{a-1}$, the index $k_a$, and $U_a$ satisfy the conditions on $S$, $k$, and $U$ in Lemma~\ref{lem12}. For each choice of a list $L_a\in\mathcal O(U_a)$, we obtain the factor $\mathcal C_{S_{a-1}}(k_a;L_a)$ and are left with $R_{U_{a-1}}(S_{a-1})$, where $U_{a-1}=U_a\setminus\underline L_a$. The last factor $R_{U_0}(\varnothing)$ equals $1$ when $U_0=\varnothing$ and equals $0$ otherwise. Hence only the terms whose lists exhaust $K^c$ need be retained. Every $(L_1,\ldots,L_r)\in\mathcal L(K^c;r)$ determines such a sequence of choices uniquely, so each tuple of lists appears exactly once. Summing over $K$ then gives \eqref{eq1}. In each term, the numerator is a product of nonnegative minors and the denominator is a product of positive principal minors.

(ii) Assume that all minors of $A$ of orders $1$ through $r$ are positive. For every $r$-element set $K$, we have $\Delta_{S_0}=1$ and $\Delta_{S_a}>0$ $(1\le a\le r)$. Let $U_r=K^c$. For $a=r,r-1,\ldots,1$, apply the recurrence in Lemma~\ref{lem12} successively to $R_{U_a}(S_{a-1}\cup\{k_a\})$. For each choice of a list $L_a\in\mathcal O(U_a)$, we obtain the factor $\mathcal C_{S_{a-1}}(k_a;L_a)$ and set $U_{a-1}=U_a\setminus\underline L_a$. Since $R_{U_0}(\varnothing)=0$ when $U_0$ is nonempty, only the terms with $U_0=\varnothing$ remain. In the factor $\mathcal C_{S_{a-1}}(k_a;L_a)$, the numerator contains only minors of order $a$, and the denominator is a power of $\Delta_{S_{a-1}}$. Since $1\le a\le r$, every minor of order $a$ in the numerator is positive, and $\Delta_{S_{a-1}}>0$, so $\mathcal C_{S_{a-1}}(k_a;L_a)>0$. Therefore every product term in the expansion of $F_{n,r}(A)$ is positive, and hence $F_{n,r}(A)\ge0$. Next assume that all minors of $A$ of orders $1$ through $r$ are nonnegative. If $\operatorname{rank} A<r$, then $\Delta_I=0$ for every $|I|\ge r$, so $F_{n,r}(A)=0$. If $\operatorname{rank} A\ge r$, then by Lemma~\ref{lem11} there exists a matrix sequence $A_l\to A$ such that all minors of each $A_l$ of orders $1$ through $r$ are positive. By the continuity of $F_{n,r}$, we obtain $F_{n,r}(A)\ge0$.

When only the minors of orders $1$ through $r$ are nonnegative, the step of omitting the summands with $\Delta_K=0$ in \eqref{eq1} may fail. We now construct a matrix of rank $r$ to show that requiring only its minors of orders $1$ through $r-1$ to be nonnegative is not sufficient to imply $F_{n,r}(A)\ge0$. Given $2\le r\le n$, set $C=(1/(i+j))_{1\le i\le r,\,1\le j\le r-1}$ and $H=CC^{\mathsf T}$. By Lemma~\ref{lem9}(i), with $x_i=i$ and $y_j=j$, all minors of the resulting matrix $C$ are positive. Let $1\le q\le r-1$. For any index sets $I,J\subseteq[r]$ with $|I|=|J|=q$, from $H=CC^{\mathsf T}$ and Lemma~\ref{lem9}(ii), we obtain
\[
 \operatorname{det} H[I,J]=\sum_{\substack{K\subseteq[r-1]\\ |K|=q}}
                 \operatorname{det} C[I,K]\,\operatorname{det} C[J,K].
\]
The right-hand side has $\binom{r-1}{q}\ge1$ summands. For each $K$, both minors $\operatorname{det} C[I,K]$ and $\operatorname{det} C[J,K]$ of order $q$ are positive, so their product is positive. Hence $\operatorname{det} H[I,J]>0$. In particular, $H$ has a nonzero minor of order $r-1$. Also, $\operatorname{rank} H\le\operatorname{rank} C\le r-1$, so $\operatorname{rank} H=r-1$. For $\varepsilon\ge0$, set $B(\varepsilon)=H-\varepsilon E_{rr}$. Since all minors of $B(0)=H$ of orders $1$ through $r-1$ are positive, and there are only finitely many such minors, each depending continuously on $\varepsilon$, we can choose a sufficiently small $\varepsilon>0$ such that all minors of $B(\varepsilon)$ of orders $1$ through $r-1$ remain positive. Fix such an $\varepsilon$ and write $B=B(\varepsilon)=(b_{ij})$. Expanding the two determinants along the last row, the cofactor of the last entry is $\operatorname{det} H[[r-1],[r-1]]$ in both cases, and all other terms are the same. Since $\operatorname{det} H=0$, we obtain
\[
 \operatorname{det} B=-\varepsilon\operatorname{det} H[[r-1],[r-1]]<0.
\]
Let $m=n-r+1$ and $b=b_{rr}$. Keep $m$ copies of the last row and $m$ copies of the last column of $B$, placed consecutively after the first $r-1$ rows and the first $r-1$ columns, respectively, and denote the resulting $n\times n$ matrix by $A$. Repeating rows and columns does not change the rank, and $B$ is nonsingular, so $\operatorname{rank} A=\operatorname{rank} B=r$. Take any minor of $A$ of order less than $r$. If the selected rows contain two rows from the last $m$ rows, or the selected columns contain two columns from the last $m$ columns, then this minor is zero; otherwise, since the copied rows and columns are consecutive, the resulting minor equals some positive minor of $B$ of the same order. Compare the coefficients of $t^r$ in the identity of Lemma~\ref{lem7}. If $|I|<r$, then the degree of $(t-1)^{|I|}$ is less than $r$; if $|I|>r$, then $\Delta_I=0$ because $\operatorname{rank} A=r$. Thus it suffices to sum over index sets with $|I|=r$. In this case the leading coefficient of $(t-1)^r$ is $1$, and hence
\[
 F_{n,r}(A)=\sum_{|K|=r}\Delta_K\,\operatorname{per} A[K^c,K^c].
\]
We have $\Delta_K\ne0$ if and only if $K$ contains the first $r-1$ indices together with one of the last $m$ indices. In this case $\Delta_K=\operatorname{det} B$, and the complementary principal submatrix is the $(m-1)\times(m-1)$ matrix all of whose entries are $b$. When $m>1$, the permutation expansion of its permanent has $(m-1)!$ terms, each equal to $b^{m-1}$, so the permanent is $(m-1)!\,b^{m-1}$; when $m=1$, the complementary principal submatrix is empty and its permanent is $1$. Since $b$ is a positive first-order minor of $B$, summing over these $m$ choices gives
\[
 F_{n,r}(A)=m!\,b^{m-1}\operatorname{det} B<0.
\]
This completes the proof.\qed

\section{Proof of Theorem~\ref{thm2}}\label{sec4}

(i) Assume that $A$ is Hermitian positive definite or strictly totally positive. For two partitions $\lambda,\mu$ of $n$, let $Q=D_\lambda-D_\mu$. Let $A_k=A[[k],[k]]$, $p_k=\operatorname{det} A_k$, $p_0=1$. The leading principal minors of a Hermitian positive definite matrix and of a strictly totally positive matrix are positive, so $b_k=p_k/p_{k-1}>0$. For $2\le k\le n$, let $B_k=A_k-b_kE_{kk}$, where $E_{kk}$ is the $k\times k$ matrix unit.

First assume that $A$ is Hermitian positive definite. For each $2\le k\le n$, both $A_k$ and $A_{k-1}$ are principal submatrices of $A$, hence both are Hermitian positive definite; in particular, $A_{k-1}$ is invertible. Write $u_k=(a_{1k},\ldots,a_{k-1,k})^{\mathsf T}$. Partition $A_k$ according to its last row and last column. By the block formula in Lemma~\ref{lem13},
\[
 A_k=\begin{pmatrix}A_{k-1}&u_k\\ u_k^*&a_{kk}\end{pmatrix},
 \qquad b_k=\frac{p_k}{p_{k-1}}=a_{kk}-u_k^*A_{k-1}^{-1}u_k.
\]
After subtracting $b_k$ from $a_{kk}$, the Schur complement of $B_k$ with respect to $A_{k-1}$ is $(a_{kk}-b_k)-u_k^*A_{k-1}^{-1}u_k=0$. Therefore, by Lemma~\ref{lem13}, $B_k$ is a Hermitian positive semidefinite matrix of rank $k-1$.
When $A$ is strictly totally positive, Lemma~\ref{lem14} gives $A_k=L_k\operatorname{diag}(c_1,\ldots,c_k)U_k$.
Since $L_k$ and $U_k$ are unit lower triangular and unit upper triangular matrices, respectively, $A_j$ equals the product of the leading $j\times j$ principal submatrix of $L_k$, $\operatorname{diag}(c_1,\ldots,c_j)$, and the leading $j\times j$ principal submatrix of $U_k$. Taking determinants gives $p_j=c_1\cdots c_j$, which implies $c_j=p_j/p_{j-1}=b_j$ $(1\le j\le k)$. Let $e_k$ be the $k$-th standard column vector. From $L_ke_k=e_k$ and $e_k^{\mathsf T}U_k=e_k^{\mathsf T}$, we get $L_kE_{kk}U_k=E_{kk}$. Hence subtracting $b_kE_{kk}$ from $A_k$ amounts to replacing the last diagonal entry $b_k$ of the diagonal factor by zero, that is,
\[
 B_k=L_k\operatorname{diag}(b_1,\ldots,b_{k-1},0)U_k.
\]
All factors on the right-hand side are totally nonnegative, so by Lemma~\ref{lem9}(ii), $B_k$ is totally nonnegative. Since $L_k$ and $U_k$ are invertible and $b_1,\ldots,b_{k-1}$ are all positive, the rank of $B_k$ equals the rank $k-1$ of the middle diagonal matrix.

For a $k\times k$ matrix $C$, let $C^\circ=C\oplus I_{n-k}$, and when $k=n$ take $C^\circ=C$. Then $Q(A_k^\circ)$, $Q(B_k^\circ)$, and $Q(A_{k-1}^\circ)$ are all computed using the same pair of characters of $S_n$. In the permutation expansion of $Q((B_k+tE_{kk})^\circ)$, if $\sigma(k)\ne k$, then the corresponding term does not contain $t$. If $\sigma(k)=k$, then the factor from row $k$ is $(B_k)_{kk}+t$, and the remaining rows do not take entries from column $k$. Therefore, the coefficient of $t$ in this term equals the term given by the same permutation in the expansion of $Q(A_{k-1}^\circ)$, and the weights of the two terms are both $\chi_{\lambda}(\sigma)/d_\lambda-\chi_{\mu}(\sigma)/d_\mu$. Since the $k$-th row of $A_{k-1}^\circ$ has only the diagonal entry $1$ nonzero, all terms with $\sigma(k)\ne k$ in its expansion are zero. This shows that the constant term of $Q((B_k+tE_{kk})^\circ)$ is $Q(B_k^\circ)$, the coefficient of $t$ is $Q(A_{k-1}^\circ)$, and there are no higher-degree terms. Taking $t=b_k$, from $A_k=B_k+b_kE_{kk}$ we obtain
\[
 Q(A_k^\circ)=Q(B_k^\circ)+b_kQ(A_{k-1}^\circ).
\]
Since $A_1^\circ$ is a diagonal matrix, every permutation term for a non-identity permutation contains a zero off-diagonal entry. For any $\nu\vdash n$, the weight of the identity permutation in $D_\nu$ is $\chi_{\nu}(e)/d_\nu=1$, which implies that both $D_\lambda(A_1^\circ)$ and $D_\mu(A_1^\circ)$ equal the product of the diagonal entries of $A_1^\circ$. Hence $Q(A_1^\circ)=0$. Dividing both sides of the recurrence by $p_k$ and substituting $b_k=p_k/p_{k-1}$, we get
\[
 \frac{Q(A_k^\circ)}{p_k}-\frac{Q(A_{k-1}^\circ)}{p_{k-1}}
 =\frac{Q(B_k^\circ)}{p_k}.
\]
Summing over $k=2,\ldots,n$, the intermediate terms on the left-hand side cancel in pairs. Using $A_n^\circ=A$ and $Q(A_1^\circ)=0$, and multiplying both sides by $p_n$, we obtain
\[
 Q(A)=\sum_{k=2}^n\frac{p_n}{p_k}Q(B_k^\circ).
\]
When $A$ is Hermitian positive definite, take $\mathcal A=\operatorname{HPSD}_n$. When $A$ is strictly totally positive, take $\mathcal A=\operatorname{TNN}_n$. If $B_k$ is Hermitian positive semidefinite, then the quadratic form of the direct sum matrix $B_k^\circ$ is $x^*B_kx+y^*y\ge0$. If $B_k$ is totally nonnegative, then for any minor of $B_k^\circ$, when the selected row index set and column index set in the identity block are different, the minor is zero; when they are the same, the minor equals the corresponding minor of $B_k$. Hence $B_k^\circ$ belongs to $\mathcal A$, and its rank is $(k-1)+(n-k)=n-1$. Since every $p_j>0$, all coefficients $p_n/p_k$ are positive. If $Q$ is nonnegative on all matrices in $\mathcal A$ of rank $n-1$, then every $Q(B_k^\circ)\ge0$. Therefore every term $(p_n/p_k)Q(B_k^\circ)$ in the expansion of $Q(A)$ is nonnegative, so $Q(A)\ge0$. For an arbitrary Hermitian positive semidefinite matrix $A$, let $\varepsilon\downarrow0$; then the Hermitian positive definite matrices $A+\varepsilon I$ converge to $A$. For an arbitrary totally nonnegative matrix $A$, Lemma~\ref{lem10} shows that there exists a sequence of strictly totally positive matrices converging to $A$. By the continuity of $Q$, we have $Q(A)\ge0$ for every $A\in\mathcal A$. By Lemma~\ref{lem11}, when $q=n-1$, every totally nonnegative matrix of rank $n-1$ can be approximated by totally nonnegative matrices of the same rank all of whose minors of orders $1$ through $n-1$ are positive. By the continuity of $Q$, it suffices to check $Q(B)\ge0$ for totally nonnegative matrices $B$ of rank $n-1$ all of whose minors of orders $1$ through $n-1$ are positive. Conversely, if $Q(A)\ge0$ for every $A\in\mathcal A$, then every matrix in $\mathcal A$ of rank $n-1$ also satisfies the inequality.
Let $\beta=(2,1^{n-2})$. By Lemma~\ref{lem5}, when $j=n-1$, the expansion of $T_{n-1}(A)$ contains only the term $F_{n,n}(A)$. Since $T_{n-1}(A)=\operatorname{det} A$, we have $F_{n,n}(A)=\operatorname{det} A$. When $j=n-2$, the same lemma gives
$\operatorname{Imm}_{\chi_{\beta}}(A)=F_{n,n-1}(A)+(n-1)\operatorname{det} A$. By Lemma~\ref{lem1}(ii), $d_\beta=n-1$.
Then Lemma~\ref{lem17} gives
\[
 (n-1)\bigl(D_\beta(A)-\operatorname{det} A\bigr)=F_{n,n-1}(A)
   =\sum_{i=1}^n a_{ii}\Delta_{[n]\setminus\{i\}}-n\operatorname{det} A.
\]
When $\operatorname{rank} A\le n-2$, the determinant of $A$ and all its $(n-1)\times(n-1)$ principal minors are zero. Substituting into the principal-minor expansion of $(n-1)(D_\beta(A)-\operatorname{det} A)$ gives $D_\beta(A)=\operatorname{det} A=0$. Take $M=(m_{ij})=J_2\oplus I_{n-2}$ (for $n=2$, take $M=J_2$). Then $M$ is both totally nonnegative and positive semidefinite, and $\operatorname{rank} M=n-1$. Among the $(n-1)\times(n-1)$ principal minors of $M$, those obtained by deleting the first or the second index are equal to $1$, and all others are zero. Substituting these principal minors together with $m_{11}=m_{22}=1$ and $\operatorname{det} M=0$ into the principal-minor expansion of $(n-1)(D_\beta(M)-\operatorname{det} M)$ gives
\[
 D_\beta(M)-\operatorname{det} M=\frac{2}{n-1}>0.
\]
Therefore, the inequality $\operatorname{det} A\ge D_\beta(A)$ holds with equality for every totally nonnegative matrix of rank at most $n-2$ and every Hermitian positive semidefinite matrix of rank at most $n-2$, while the matrix $M$ of rank $n-1$ does not satisfy this inequality.

(ii) Let $n\ge3$. Use the notation $P,F_H,F_T$ and $m=(n-1)^2$ from the introduction. Since $d_\lambda d_\mu>0$, determining $D_\lambda(A)\ge D_\mu(A)$ on $\mathcal A$ is equivalent to determining $P(A)\ge0$. Let $S=\operatorname{diag}(s_1,\ldots,s_n)$ and $T=\operatorname{diag}(t_1,\ldots,t_n)$. For each $\sigma\in S_n$, when passing from $A$ to $SAT$, the factor taken from row $i$ changes from $a_{i,\sigma(i)}$ to $s_i a_{i,\sigma(i)}t_{\sigma(i)}$. Since $\sigma(1),\ldots,\sigma(n)$ is a permutation of $1,\ldots,n$, every permutation term is multiplied by the same factor $(\prod_i s_i)(\prod_j t_j)=(\operatorname{det} S)(\operatorname{det} T)$. Summing the permutation terms with their original weights gives
\[
 P(SAT)=(\operatorname{det} S)(\operatorname{det} T)P(A).
\]
In particular, if $S$ is invertible and $T=S^*$, then the multiplier on the right-hand side is $|\operatorname{det} S|^2>0$. If $S$ and $T$ are both positive diagonal matrices, then $\operatorname{det} S>0$ and $\operatorname{det} T>0$, so $(\operatorname{det} S)(\operatorname{det} T)>0$.

First consider Hermitian positive semidefinite matrices. For a Hermitian matrix $A$, the products of matrix entries corresponding to inverse permutations are complex conjugates of each other, and the irreducible characters take the same integer value on them, so each $D_\lambda(A)$ and $P(A)$ is real.
Assume that $A\in\operatorname{HPSD}_n$ has rank $n-1$. Multiply the square roots of its positive eigenvalues by the corresponding orthonormal eigenvectors, and use the resulting vectors as columns to form $X$; then $A=XX^*$. By an arbitrarily small perturbation of the first $n-1$ rows of $X$, the square matrix formed by these $n-1$ rows can be made invertible. Indeed, if the original square matrix is $Z_0$, then $\operatorname{det}(Z_0+tI)$ is a monic polynomial, so one can choose a real number $t$ arbitrarily close to zero such that $Z_0+tI$ is invertible. Denote the invertible square matrix obtained after perturbation by $Z$. Perform the QR decomposition $Z^*=U_0 R$, where $U_0$ is a unitary matrix and $R$ is an upper triangular matrix with positive diagonal entries. Multiply the perturbed factor on the right by $U_0$; its first $n-1$ rows then form the lower triangular matrix $ZU_0=R^*$. Then make an arbitrarily small perturbation of the last row, and denote the final factor by $\widetilde X=(\widetilde x_{ij})$, with $\widetilde x_{n,n-1}\ne0$. Since right multiplication by a unitary matrix does not change the Gram matrix, and the map $X\mapsto XX^*$ is continuous, we have $\widetilde X\widetilde X^*\to A$ as the two perturbations tend to zero.
Divide the first $n-1$ rows of $\widetilde X$ by their respective positive diagonal entries, divide the last row by $|\widetilde x_{n,n-1}|$, and append a zero column on the right. Denote the resulting matrix by $Y=(y_{ij})$. Let $u_1=1$. For $j=1,\ldots,n-1$, if $y_{j+1,j}\ne0$, take $u_{j+1}=u_j\overline{y_{j+1,j}}/|y_{j+1,j}|$; if $y_{j+1,j}=0$, take $u_{j+1}=u_j$. Let $U=\operatorname{diag}(u_1,\ldots,u_n)$. Then the $(j+1,j)$ entry of $UYU^*$ equals $|y_{j+1,j}|$. Its first $n-1$ diagonal entries and the $(n,n-1)$ entry are all $1$, and the remaining entries on the first subdiagonal are all real, which shows that $UYU^*$ is a value of the matrix $V$ in the introduction with $s=1$. Let $D$ be the positive diagonal matrix corresponding to the above row scaling, and set $S=UD$. Since appending a zero column and right multiplication by a unitary matrix do not change the Gram matrix, for $V=UYU^*$ we have $VV^*=S\widetilde X\widetilde X^*S^*$. Hence
\[
 P(VV^*)=|\operatorname{det} S|^2P(\widetilde X\widetilde X^*).
\]
If $F_H$ is nonnegative on $\mathbb R^m$, then $P(VV^*)\ge0$. Since $|\operatorname{det} S|^2>0$, we have $P(\widetilde X\widetilde X^*)\ge0$. Letting the two perturbations tend to zero, from $\widetilde X\widetilde X^*\to A$ and the continuity of $P$ we get $P(A)\ge0$. This shows that $D_\lambda(A)\ge D_\mu(A)$ holds for every $A\in\operatorname{HPSD}_n$ of rank $n-1$. By Theorem~\ref{thm2}(i), the inequality holds for all $A\in\operatorname{HPSD}_n$, that is, $P$ is nonnegative on $\operatorname{HPSD}_n$. Conversely, if $P$ is nonnegative on $\operatorname{HPSD}_n$, then for each set of real parameters, since $VV^*\in\operatorname{HPSD}_n$, we have $F_H=P(VV^*)\ge0$.

Now consider totally nonnegative matrices. For each set of real parameters, the matrix $E_0$ used in constructing $W$ is a nonnegative diagonal matrix, and each of the remaining factors is an entrywise nonnegative upper bidiagonal or lower bidiagonal matrix. In any nonzero minor of such a bidiagonal matrix, only the permutation term that pairs row and column indices in increasing order is nonzero. The sign of this permutation is $1$, and all selected matrix entries are positive, so every nonzero minor is positive, and each factor is totally nonnegative. By Lemma~\ref{lem9}(ii), $W$ is totally nonnegative. Assume that $M\in\operatorname{TNN}_n$ has rank $n-1$ and all its minors of orders $1$ through $n-1$ are positive. By Lemma~\ref{lem10}, there exists a sequence of strictly totally positive matrices $A_l\to M$. By Lemma~\ref{lem14}, write $A_l=L_l\operatorname{diag}(b_{1,l},\ldots,b_{n,l})U_l$. From the proof of Theorem~\ref{thm2}(i),
\[
 b_{n,l}=\frac{\operatorname{det} A_l}{\operatorname{det} A_l[[n-1],[n-1]]},\qquad
 M_l:=A_l-b_{n,l}E_{nn}
     =L_l\operatorname{diag}(b_{1,l},\ldots,b_{n-1,l},0)U_l.
\]
Since $\operatorname{det} A_l\to\operatorname{det} M=0$ and $\operatorname{det} A_l[[n-1],[n-1]]\to\operatorname{det} M[[n-1],[n-1]]>0$, we have $b_{n,l}\to0$, hence $M_l\to M$. For each fixed $l$, we omit the subscript $l$ from the factors and pivots below. Let $D=\operatorname{diag}(b_1,\ldots,b_{n-1},1)$. From $DE_0=\operatorname{diag}(b_1,\ldots,b_{n-1},0)$ we get $M_l=LDE_0U$. Multiplying both sides on the left by $D^{-1}$ gives
\[
 D^{-1}M_l=L'E_0U,\qquad L'=D^{-1}LD.
\]
Write $D=\operatorname{diag}(\delta_1,\ldots,\delta_n)$. In $L'=D^{-1}LD$, each factor $X_j^-(t)$ becomes $X_j^-(t\delta_j/\delta_{j+1})$, so all parameters remain positive.
Take positive diagonal matrices $S=\operatorname{diag}(s_1,\ldots,s_n)$ and $T=\operatorname{diag}(t_1,\ldots,t_n)$, where $t_j=1/s_j$ for $j<n$. From $SE_0T=E_0$ we obtain
\[
 SD^{-1}M_lT=(SL'S^{-1})E_0(T^{-1}UT).
\]
For $1\le j<n$, let $c_j$ be the parameter of the first factor in $L'$ with index $j$. Set $s_1=1$, and for $j=1,\ldots,n-1$ take successively $s_{j+1}=s_j/c_j$. In $SL'S^{-1}$, the parameter of the factor $X_j^-(c_j)$ with index $j$ becomes $c_js_{j+1}/s_j=1$. At this point $t_j=1/s_j$ $(j<n)$ is determined, while $t_n$ can be chosen freely. Let $u$ be the parameter of the first factor in $U$ with index $n-1$, and take $t_n=t_{n-1}/u$; then the parameter of this factor in $T^{-1}UT$ becomes $ut_n/t_{n-1}=1$. The parameters of the remaining factors are all positive. Taking $y_c$ to be the positive square roots of these parameters, we obtain the matrix $W=SD^{-1}M_lT$ in the introduction with $s=1$. Therefore, if $F_T$ is nonnegative on $\mathbb R^m$, then for every $l$, at the above parameter values with $s=1$, we have $P(W)\ge0$. Since $P(W)=\operatorname{det}(SD^{-1})\operatorname{det}(T)P(M_l)$ and both determinants are positive, we have $P(M_l)\ge0$ for every $l$. Taking the limit gives $P(M)\ge0$. This shows that $D_\lambda(M)\ge D_\mu(M)$ holds for every totally nonnegative matrix $M$ of rank $n-1$ all of whose minors of orders $1$ through $n-1$ are positive. By Theorem~\ref{thm2}(i), the inequality holds for all $M\in\operatorname{TNN}_n$, that is, $P$ is nonnegative on $\operatorname{TNN}_n$. Conversely, if $P$ is nonnegative on $\operatorname{TNN}_n$, then for arbitrary real parameters $s,y_c$, including the case $s=0$, from $W\in\operatorname{TNN}_n$ we obtain $F_T=P(W)\ge0$.
In summary, $\lambda\succeq_{\operatorname{HPSD}_n}\mu$ if and only if $F_H$ is nonnegative on $\mathbb R^m$, and $\lambda\succeq_{\operatorname{TNN}_n}\mu$ if and only if $F_T$ is nonnegative on $\mathbb R^m$. By Lemma~\ref{lem19}, these two nonnegativity conditions are equivalent to $\operatorname{sig} H(F_H)=1$ and $\operatorname{sig} H(F_T)=1$, respectively. Substituting $d=2n$ and $d=2n(m-1)$ into $(d+1)^m$ gives the orders of $H_{\operatorname{HPSD}_n}(\lambda,\mu)$ and $H_{\operatorname{TNN}_n}(\lambda,\mu)$. By diagonalizing the trace-form matrix through a rational congruence transformation, its signature can be computed exactly from the numbers of positive and negative diagonal entries.\qed

\section{Conclusion}\label{sec5}

In this paper, using minor quotients, we give a termwise nonnegative expansion of the length sum of monomial immanants on totally nonnegative matrices. For totally nonnegative matrices and Hermitian positive semidefinite matrices, we provide an optimal unified rank bound and a finite algebraic criterion for comparing normalized immanants. How to reduce the computational cost of the trace-form criterion is worthy of further study. For Hermitian positive semidefinite matrices, it is also worth investigating whether the comparison relation between the corresponding normalized immanants can be determined directly from the Young diagrams of the two partitions.

\noindent{\bf Data Availability}\\
{No data were used to support this study.}

\end{document}